\documentclass{amsart}
\usepackage{graphicx}
\usepackage{todonotes}
\usepackage{rotating}
\usepackage{mathtools}
\usepackage[utf8]{inputenc}
\usepackage{ mathrsfs }
\usepackage{caption}
\usepackage{amssymb}
\usepackage{amsthm,amsmath}
\usepackage{todonotes}
\usepackage{tikz}
\usepackage{enumitem}
\usetikzlibrary{decorations.pathreplacing,calligraphy}
\usepackage{tikz}
\usepackage{pgfplots}
\pgfplotsset{compat=1.18}
\usepgfplotslibrary{groupplots}
\newtheorem{theorem}{Theorem}
\newtheorem{proposition}{Proposition}
\newtheorem{definition}{Definition}

\newtheorem{remark}{Remark}

\newtheorem{lemma}{Lemma}
\newtheorem{claim}{Claim}

 \author{Alexandro Luna}

 \address{Department of Mathematics, The Ohio State University, Columbus OH 43210, USA}

 \email{luna.165@osu.edu}

\title[Spectra of Multidimensional Schr\"odinger Operators]{Thin Cantor Sets with Thick Sumsets as Spectra of Multidimensional Schr\"odinger Operators}

\begin{document}

\begin{abstract} \noindent It is known that sums of zero-dimensional Cantor sets can have full dimension and even contain an interval. We show that this phenomenon happens densely for the spectra of square limit-periodic discrete Schr\"odinger operators. Precisely, given a perfect gap-rich set $Y\subset \mathbb R$, denoting $\mathrm{LP}\left(\mathbb Z, Y\right)$ to be the set of limit-periodic sequences over $Y$, there is a dense set of $\mathrm{LP}^2\left(\mathbb Z, Y\right)$ such that for any element $(x, y)$ in this set, the spectra of the one-dimensional limit-periodic Schr\"odinger operators associated to $x$ and $y$ are both Cantor sets of zero Hausdorff dimension, but their sumset, which coincides with the spectrum of the corresponding square operator associated to $(x, y)$, contains an interval. We also demonstrate a higher-dimensional version of this result. 
\end{abstract}

\maketitle
\section{Introduction}
We are interested in the $d$\textit{-dimensional discrete limit-periodic Schr\"odinger operator} 
$H^{(d)}_{x^1,\dots, x^d}:\ell^2\left(\mathbb Z^d\right)\rightarrow \ell^2\left(\mathbb Z^d\right)$ via 
\begin{equation}\label{e: LP operator definition}
   \left[H^{(d)}_{x^1,\dots, x^d}u\right]\left(n_1,\dots, n_d\right):=\left[\Delta^{(d)}u\right](n_1,\dots, n_d)+\sum_{i=1}^d x^i(n_i)u(n_1,\dots, n_d),
\end{equation}
where each \textit{potential term} $x^i$ is an element of $\mathrm{LP}\left(\mathbb Z, \mathbb R\right)$. Here, for $Y\subset \mathbb R$, the space $\mathrm{LP}\left(\mathbb Z, Y\right)$ is the closure of the space of periodic sequences over $Y$ under the $\ell^{\infty}$ norm, and for $d\geq 1$, the operator $\Delta^{(d)}$ is the $d$-dimensional discrete Laplacian\footnotemark{}.\footnotetext{$\left[\Delta^{(d)}u \right](\boldsymbol n):=\sum\limits_{\boldsymbol n' : \  \left| \boldsymbol n-\boldsymbol n'\right|= 1} u\left(\boldsymbol n'\right)$} By general principles of separable Schr\"odinger operators (see \cite[Sections~II.4, VIII.10]{ReedSimon1980} and \cite[Theorem~II.10]{ReedSimon1980}), the spectrum of such an operator is related to that of the one-dimensional operators $H_{x^i}^{(1)}$, $i=1,\dots, d$, by
\begin{equation}
  \sigma\left(H^{(d)}_{x^1,\dots, x^d}\right)=\sigma\left(H^{(1)}_{x^1}\right)+\cdots +\sigma\left(H^{(1)}_{x^d}\right).
\end{equation} 

We examine how the structures of the spectra of two one-dimensional operators $H_x^{(1)}$ and $H_y^{(1)}$ can differ from the associated \textit{square} operator $H^{(2)}_{x,y}$, for elements $x,y\in \mathrm{LP}\left(\mathbb Z, Y\right)$. A perfect set $Y\subset \mathbb R$ is \textit{gap-rich} (see Definition \ref{d: gap rich} below) if for any operator with periodic potential in $\mathrm{LP}(\mathbb Z, Y)$, it can be perturbed to omit a given point in the spectrum, except at possibly a discrete exceptional set. We prove 
\begin{theorem}\label{t: main theorem}
Suppose $Y\subset \mathbb R$ is a (perfect) gap-rich set. There exists a dense set $\mathcal A\subset \mathrm{LP}^2\left(\mathbb Z, Y  \right)$ such that for any $(x, y)\in \mathcal A$, the spectra $\sigma\left(H_{x}^{(1)}\right)$ and $\sigma\left(H_{y}^{(1)}\right)$ are both Cantor sets of zero Hausdorff dimension, and yet the spectrum $\sigma\left(H^{(2)}_{x, y}\right)=\sigma\left(H_{x}^{(1)}\right)+\sigma\left(H_{y}^{(1)}\right)$ has non-empty interior. 
\end{theorem}

It has been known since the work of Avron-Simon \cite{AvronSimon1981} that the spectra of one-dimensional limit-periodic Schr\"odinger operators are generically Cantor sets. 
It is a result by Avila \cite{Avila2009} that such spectra generically have zero Hausdorff dimension, and within the same time-frame, Damanik-Gan proved that these spectra are generically purely singular continuous with zero Lebesgue measure \cite{DamanikGan2011} and that there is a dense set of potentials for which the spectra are purely singular continuous with zero Hausdorff dimension \cite{DamanikGan2010}. Similar results were also produced for limit-periodic continuum Schr\"odinger operators in \cite{DamanikFillmanLukic2017}. More recently, by adapting the methods for limit-periodic Dirac operators from \cite{EFGL2022}, Fillman-Gradner-Hendricks \cite{FGH2026} developed a more qualitative mechanism for producing thin spectra for operators with periodic or ergodic word model potentials, and proved that operators with sieved limit-periodic potentials generically have a Cantor spectrum with zero Hausdorff dimension. So, limit-periodic models are a natural one for observing zero-dimensional spectra. We demonstrate that for limit-periodic potentials, their spectra can have ``large" sumsets, where these sumsets correspond to the spectra of higher-dimensional models,  while the spectra themselves are ``small", which is a phenomenon that has been extensively studied for general Cantor sets.

The spectra of various multidimensional models have also been analyzed. In \cite{DamanikFillmanGorodetski2019}, the authors construct examples of almost-periodic multidimensional Schr\"odinger operators whose spectrum is a generalized Cantor set of zero lower box-counting dimension. The same authors have also constructed examples of such multidimensional operators whose spectrum is mixed \cite{DamanikFillmanGorodetski2021} (i.e., contains a half-line and a Cantor set). That is, multidimensional models can exhibit various types of topological structure in their spectra. Our result demonstrates that the topological structure of a spectrum may look completely different from that of an associated higher-dimensional model. 

There have been many works addressing sufficient conditions needed for Cantor sets to have sumsets with positive measure and/or non-empty interior. A notable tool has been the notion of \textit{thickness} and the so-called Gap Lemma, first developed by Newhouse \cite{Newhouse1970, Newhouse1979}, to establish the phenomenon of persistent homoclinic tangencies.  Roughly, sets whose product of thicknesses is greater than $1$ must contain an interval in their sumset. This notion and sufficiency have been generalized to various extents \cite{HuntKanYorke1993, A1999, FalconerYavicoli2022, Yavicoli2023}. In \cite{HareONeil2000}, the authors construct Cantor sets of zero-thickness that have an interval sumset, demonstrating that this sufficient condition is far from a necessary one. 

For Cantor sets with dynamical structure, more can be said about their sumsets. Namely, for a generic pair of dynamically defined Cantor sets, their sumset contains an interval if their sum of Hausdorff dimensions is greater than $1$ \cite{MoreiraYoccoz2001}. A subclass of these Cantor sets are affine Cantor sets, and techniques such as absolute continuity of convolution measures, have been used to determine conditions which guarantee that the sum of two such sets has positive Lebesgue measure \cite{Solomyak1997, ShmerkinSolomyak2016}. 
These techniques have also been adapted to ergodic Schr\"odinger operators with Cantor spectra that are dynamically defined, such as for the Fibonacci Hamiltonian \cite{DamanikGorodetski2018, DamanikGorodetskiSolomyak2015}. 

On the other hand, there have also been several works that investigate the extent to which Cantor sets can be small, while still having  sumsets with non-empty interior. In \cite{SS2010}, the authors show that for any non-decreasing sequence of numbers $\left(\alpha_k\right)$ taking values in $[0,1]$, there is a Cantor set $C$ such that 
\begin{equation}
    \dim_H\left( \underbrace{C+C+\cdots +C}_{k\text{ times}}\right)=\alpha_k.
\end{equation}
Furthermore, if $\alpha_{k_0}=1$ for some $k_0$, then the set can be constructed so that the sum of $k_0$-many copies of $C$ contains an interval. 
The extreme case of this instance (i.e., when the dimension jumps from zero to one) was further studied in \cite{GorodetskiLunaWood2026}, where the authors show that for any $n\in\mathbb N$, there is a Cantor set $C$ such that the sum of $(n-1)$-many copies of $C$ is a Cantor set of zero-logarithmic capacity and yet the sum of $n$-many copies of $C$ is an interval. The authors push this construction to replace the zero logarithmic capacity condition with zero Hausdorff $h$-measure, for any pre-fixed gauge function $h$.

For ergodic Schr\"odinger operators, it is a result of Simon that their spectra cannot have zero logarithmic capacity \cite{Simon2007}. Nonetheless, we show that an extreme dimension jump is possible for the spectra of $(d-1)$-dimensional, and corresponding $d$-dimensional, limit-periodic Schr\"odinger operators, and that this in fact happens densely. That is, Theorem \ref{t: main theorem} is a consequence of the following more general theorem. 

\begin{theorem}\label{t: general main theorem}
Let $Y\subset \mathbb R$ be a (perfect) gap-rich set and let $d_0\geq2$. There is a dense set $\mathcal A\subset \mathrm{LP}^{d_0}(\mathbb Z, Y)$ such that for any $\left(x^1,\dots, x^{d_0}\right)\in \mathcal A$, if $d<d_0$ and $\left(i_1,\dots, i_d\right)\in\left\{1,\dots, d_0\right\}^d$ is any $d$-tuple, then the spectrum 
\begin{equation}
    \sigma\left( H^{(d)}_{x^{i_1},\dots, x^{i_d}}  \right)=\sigma\left(H^{(1)}_{x^{i_1}}  \right)+\cdots+\sigma\left(H^{(1)}_{x^{i_d}}  \right)
\end{equation}
is a Cantor set of zero Hausdorff dimension, and yet the spectrum
\begin{equation}
    \sigma\left( H^{(d_0)}_{x^1,\dots, x^{d_0}}  \right)=\sigma\left(H^{(1)}_{x^1}  \right)+\cdots+\sigma\left(H^{(1)}_{x^{d_0}}  \right)
\end{equation}
has non-empty interior. 
\end{theorem}

\subsection{Preliminaries} 
Here, we discuss some basic properties concerning the spectra of one-dimensional discrete limit-periodic Schr\"odinger operators. We refer the reader to \cite[Chapter 8]{DF2024} for an exposition. 

Given a set $Y\subset \mathbb R$, we let $\mathrm{Per}\left(\mathbb Z, Y\right)$ denote the set of periodic sequences contained in the space $\ell^{\infty}\left(\mathbb Z, Y\right)$, equipped with the usual norm $|.|_{\infty}$. The space $\mathrm{LP}\left(\mathbb Z, Y  \right)$ is then the closure of $\mathrm{Per}\left(\mathbb Z, Y\right)$ under this norm. If $Y$ is a complete space, then $\mathrm{LP}\left(\mathbb Z, Y  \right)\subset \ell^{\infty}\left(\mathbb Z, Y\right)$. For $d\geq 1$, we equip the space $\mathrm{LP}^d\left(\mathbb Z, Y  \right)$ with the max-norm. 

Given $x\in \mathrm{LP}(\mathbb Z, \mathbb R)$, we will denote 
\begin{equation}
    \sigma^x:=\sigma\left(H_x\right). 
\end{equation}
If $x\in \mathrm{Per}(\mathbb Z, \mathbb R)$ with period $p$, then through Floquet Theory (see, for example, \cite[Chapter~7]{Teschl2000}), it is known that $\sigma^x$ is a union of at most $p$-many disjoint intervals. For general limit-periodic $x$, the spectrum $\sigma^x$ is always perfect, and as mentioned before, is generically a Cantor set of zero Hausdorff dimension \cite{AvronSimon1981, Avila2009}.

Given sequences $x, y\in \mathrm{LP}\left(\mathbb Z, Y  \right)$, by general results concerning the distance between self-adjoint operators and their spectra, their distance serves as an upper bound for the distance between the corresponding spectra $\sigma^x$ and $\sigma^y$. Namely, 
\begin{equation}\label{e: hausdorff distance less than infinity norm}
    d_H\left(\sigma^x, \sigma^y\right)\leq \left|x-y\right|_\infty.
\end{equation}
Here, $d_H$ denotes the Hausdorff distance between sets. We will also deal with the complete metric space $\left(\mathcal K(\mathbb R), d_H\right) $ where $\mathcal K(\mathbb R)$ denotes the set of compact subsets of $\mathbb R$. For $d\geq 1$, we also consider the product space $\mathcal K^d\left(\mathbb R\right)$ equipped with the max-metric and in this case, the map
\begin{equation}\label{e: cartesian map}
  \mathcal K^d(\mathbb R)\rightarrow \mathcal K(\mathbb R), \   \left(D^1,\dots, D^d\right)\mapsto D^1+\cdots +D^d
\end{equation}
is continuous. 

Another main property of these spectra is their instability under perturbations. Namely, if one perturbs a periodic sequence $x$, then the spectrum corresponding to the perturbed sequence may enjoy many more gaps than that of $\sigma^x$. Some specific estimates are given in a theorem by Fillman-Gradner-Hendricks \cite{FGH2026}. 
\begin{definition}[Definition~2.6~\cite{FGH2026}]\label{d: gap rich}
   We say that a perfect set $Y\subset \mathbb R$ is \textit{gap-rich} with \textit{exceptional set} $S\subset \mathbb R$ if $S$ is a discrete\footnotemark{} set and if for every $E\in\mathbb R\setminus S$, $x\in \mathrm{Per}(\mathbb Z,Y) $ and $\epsilon>0$, there exists a $y\in \mathrm{Per}(\mathbb Z, Y)$ such that $|x-y|_\infty<\epsilon$ and $E\not\in \sigma^y$. 
\end{definition}
\footnotetext{By discrete here, we mean locally finite.}
We refer the reader to \cite{FillmanLim2026} for a recent analysis on what types of sets can be gap-rich. 
Formally, we have 
\begin{theorem}[Theorem~4.1~\cite{FGH2026}]\label{t: gap rich theorem}
    Let $Y\subset \mathbb R$ be a gap-rich set with exceptional set $S$. For any $x\in \mathrm{Per}\left(\mathbb Z, Y\right) $ of minimal period $p$, any $\epsilon>0$ and any compact set $K\subset \mathbb R\setminus S$, there is a $N_0 \in\mathbb N$ and $c_0>0$ so that for each $N\geq N_0$, there is $z\in \mathrm{Per}\left(\mathbb Z, Y\right)$ of period $Np$ such that $|x-z|_\infty<\epsilon$ and 
\begin{equation}
    \left|K\cap \sigma^z\right|\leq e^{-c_0N}
\end{equation}
\end{theorem}

This theorem, along with some general results concerning sumsets in Section \ref{Perturbations of Sumsets}, will be the main ingredients of the proof of Theorem \ref{t: general main theorem}. 
\subsection*{Acknowledgments}
The author is grateful to Anton Gorodetski for his feedback, and to Jake Fillman for helpful conversations. 
\subsection*{Technology Statement}
The author discloses the use of ChatGPT (GPT-5.6 Sol) for literature review, minor LaTeX formatting assistance, grammatical corrections, and auditing purposes only. Otherwise, the arguments, proofs, and text were developed fully by the author. The author takes full responsibility for the correctness of the statements in this paper.

\section{Perturbations of Sumsets}\label{Perturbations of Sumsets}

Before proving the main result, we derive some preliminary tools concerning the perturbation of sets in the Hausdorff distance, and the outcome it has on related sumsets. Namely, we show that given two sets, each with finitely many non-degenerate components, then perturbing just one of the sets in the Hausdorff distance does not change their sumset too much. We precisely formulate this below.

Given an interval $I$ and $\epsilon>0$, we define 
\begin{equation}
    I_{-\epsilon}:=\left[\inf I+\epsilon, \sup I-\epsilon\right].
\end{equation}
Of course, if $\epsilon>\frac{|I|}{2}$, the set is simply empty.

Suppose $A:=\bigsqcup_{i=1}^q I^i$ is a disjoint union of finitely many closed intervals $I^i$, $i=1,\dots, q$. In this case, we say $A$ is a UFI (union of finitely many intervals) with the convention that each of its components are closed and non-degenerate. We define 
\begin{equation}
    A_{-\epsilon}:=\bigsqcup_{i=1}^q I^i_{-\epsilon}.
\end{equation}
\begin{definition}
   Let $d\geq 1$. Suppose that each $A^i$, $i=1,\dots, d$, is a UFI. Given an interval $I$, we say that the tuple $\left(A^1,\dots, A^d\right)$ is \textit{overlapping} with respect to $I$ if $I$ is a subset of the sumset $A_{-\epsilon}^1+\cdots+A_{-\epsilon}^d$ for some $\epsilon>0$. 
\end{definition}

We begin with a lemma. 
\begin{lemma}\label{lemma: Perturbation in Hausdorff distance}
    Let $A$ and $B$ be UFIs. For each $\epsilon>0$, there is a $\delta>0$ such that if $B'$ is a UFI and $d_H\left(B,B'\right)<\delta$, then $A+B_{-\epsilon}\subset A+B'$. 
\end{lemma}

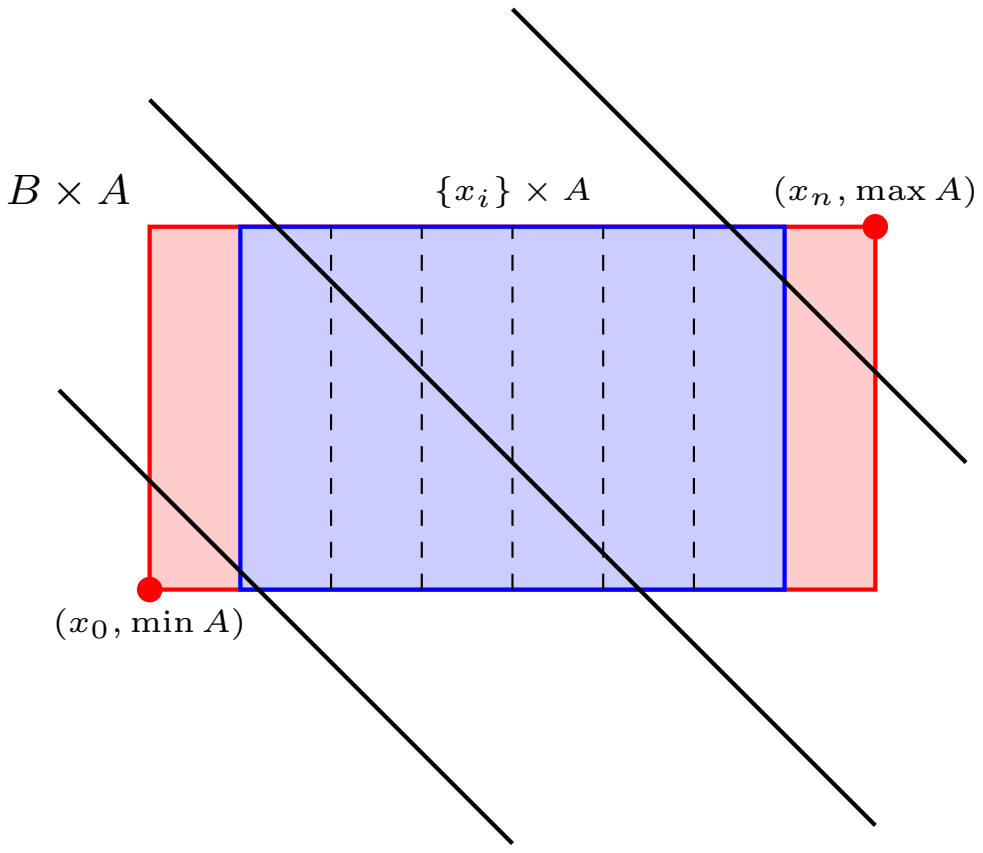
\begin{figure}[ht]
    \centering
\begin{tikzpicture}[scale=1.2]
\node[above left] at (0.5,3) {\footnotesize $B\times A$};

    \draw[fill=red!20, draw=red, thick] (0.5,1) rectangle (4.5,3);
    
    \fill[red] (0.5,1) circle (2pt) ;
\node[below] at (0.5, 1) {\tiny $\left(x_0, \min A\right)$};

 \fill[red] (4.5,3) circle (2pt) ;
\node[above] at (4.5,3) {\tiny $\left(x_n, \max A\right)$};

    \draw[fill=blue!20, draw=blue, thick] (1,1) rectangle (4,3);

    \draw[dashed] (1.5,1) -- (1.5,3);
    \draw[dashed] (2,1) -- (2,3);
    \draw[dashed] (2.5,1) -- (2.5,3) node[above] {\tiny $\left\{x_i\right\}\times A$};
    \draw[dashed] (3,1) -- (3,3);
    \draw[dashed] (3.5,1) -- (3.5,3);

   \draw[thick] (0,2.1) -- (2.5,-0.4);
    \draw[thick] (0.5,3.7) -- (4.5,-0.3);

    \draw[thick] (2.5,4.2) -- (5,1.7);
\end{tikzpicture}
    \caption{Illustration of Claim \ref{claim: intersection of cartesian product}. The outer rectangle in red is $B\times A$ and the inner rectangle in blue is $\left[x_1,x_{n-1}\right]\times A$. The lines on the left and right intersect $\{x_0\}\times A$ and $\{x_n\}\times A$, respectively. The line in the middle intersects both ``horizontal" boundaries of the rectangle $B\times A$.}
    \label{fig: intersection in cartesian product}
\end{figure}

\begin{proof}
    We first consider the case when $A$ and $B$ are both non-degenerate closed intervals. Write $B=[a,b]$ and choose $n$ so large that $\tau:=\frac{b-a}{n}<\min\left\{ \epsilon, \frac{|A|}{2}\right\}$. Let $B'$ be a UFI satisfying $d_H\left(B,B'\right)<\frac{\tau}{2}$. 
    
    Denote $x_i:=a+\frac{b-a}{n}i$, for $i=0,1,\dots, n$. Let $L:=\{y=-x+t\}$ for some $t\in\mathbb R$ that intersects $\left[x_1,x_{n-1}\right]\times A$ (i.e., $t\in A+\left[x_1,x_{n-1}\right]\supset A+B_{-\tau}$). It suffices to show that $L$ intersects $B'\times A$.

    \begin{claim}\label{claim: intersection of cartesian product}
      $L$ must intersect both $ \left\{x_j\right\}\times A$ and $\left\{x_{j+1}\right\}\times A$ for some $j=0,1,\dots, n-1.$
    \end{claim}
    \begin{proof}
       If $L$ intersects $\{x_0\}\times A$ or $ \{x_n\}\times A$, then we are done, as then $L$ must necessarily intersect $\{x_1\}\times A$ or $\{x_{n-1}\}\times A$, respectively (see left and right lines in Figure \ref{fig: intersection in cartesian product}). Otherwise, $L$ must intersect both lines $ B\times \{\max A \}$ and $B\times \{\min A\}$, which we note can only happen if $|B|\geq |A|$ (see middle line in Figure \ref{fig: intersection in cartesian product}). But then, the projection of $L\cap \left(B\times A\right)$ onto $B\times \{\min A\}$, denoted $\mathrm{proj}_B\left(L\right)$,
       is an interval of length precisely $|A|$. Since $\frac{b-a}{n}<\frac{|A|}{2}$, it follows that there is some $i=0,\dots, n-1$, such that $\left(x_i, \min A\right)$ and $\left(x_{i+1}, \min A\right)$ are contained in $\mathrm{proj}_B\left(L\right)$. This exactly means that $L$ intersects $\{x_i\}\times A$ and $\{x_{i+1}\}\times A$. 
    \end{proof}

    Since $d_H\left(B, B'\right)<\frac{\tau}{2}=\frac{b-a}{2n}$, there must be a $x\in B'$ such that $x_j\leq x \leq x_{j+1}$ and so $L$ intersects $\{x\}\times A$. This is enough to conclude that $L$ intersects $B'\times A$ or equivalently, $A+B_{-\tau}\subset A+B'$, which gives the needed result, in this case. 
    
    Now, for general $A$ and $B$, we may apply the above argument to each pair of intervals $J_A, J_B$ where $J_A$ is a component of $A$ and $J_B$ is a component of $B$. Here, it is essential that each set has only finitely many components. 
\end{proof}

We now derive the main principle as mentioned before.

\begin{proposition}\label{prop: overlapping multisum}
Let $d\geq 1$. Suppose that $\left(A, B^1,\dots, B^d\right)$  is overlapping with respect to an interval $I$. Then, there is a $\delta>0$ such that if $d_H\left(B^i, C^i   \right)<\delta$ for all $i=1,\dots, d$, then $\left(A, C^1,\dots, C^d\right)$ is overlapping with respect to $I$. 
\end{proposition}

\begin{proof} Fix $d\geq 1$. Notice that for any $\eta>0$, we have
    $$B^1_{-\eta}+\cdots+B^d_{-\eta}\subset \left(B^1+\cdots+B^d\right)_{-\eta}.$$
    So, we may choose an $\epsilon>0$ so that 
    \begin{equation}
        I\subset A_{-\epsilon}+\left(B^1+\cdots+B^d\right)_{-\epsilon}.
    \end{equation}
 Now, by an application of Lemma \ref{lemma: Perturbation in Hausdorff distance}, there is a $\delta'>0$ so that $d_H\left(B^1+\cdots+B^d, C\right)<\delta'$ implies 
\begin{equation}\label{e: perturbed sum containment in multidimensional proof}
    A_{-\epsilon}+\left(B^1+\cdots+B^d\right)_{-\epsilon}\subset A_{-\epsilon}+C.
\end{equation}
By continuity of the map \eqref{e: cartesian map}, one may choose $\delta>0$ so that if $d_H\left(D_i,B_i\right)<\delta$ for all $i=1,\dots, d$, then the sets $D^1+\cdots+D^d$ and $B^1+\cdots+B^d$ are $\frac{\delta'}{2}$-close to each other. 

For each $i=1,\dots, d$, let $C^i$ be a UFI that is $\delta$-close to $B^i$. Then, again by continuity of the map \eqref{e: cartesian map}, one may choose $\eta\in(0,\epsilon)$ so that $C^1+\cdots+ C^d$ and $C^1_{-\eta}+\dots+C^d_{-\eta}$ are $\frac{\delta'}{2}$-close. Then,
\begin{align*}
    &d_H\left(B^1+\cdots+B^d, C^1_{-\eta}+\cdots+C^d_{-\eta}\right)\\
    &\leq d_H\left(B^1+\cdots+B^d,C^1+\cdots+ C^d\right)+d_H\left(C^1+\cdots+ C^d, C^1_{-\eta}+\cdots+C^d_{-\eta}\right)\\
    &<\delta',
\end{align*}
so that by \eqref{e: perturbed sum containment in multidimensional proof}, we have
\begin{align*}
    I&\subset  A_{-\epsilon}+\left(B^1+\cdots+B^d\right)_{-\epsilon}\\
    &\subset A_{-\epsilon}+C^1_{-\eta}+\dots+C^d_{-\eta}\subset A_{-\eta}+C^1_{-\eta}+\dots+C^d_{-\eta}.
\end{align*}
Hence, $\left(A, C^1, \dots, C^d\right)$ is overlapping with respect to $I$.
\end{proof}

\begin{remark}

We note the above process works since we left one of the sets unperturbed. Perturbing all sets simultaneously may not preserve a common interval in the sumset. In fact, the sumset may have arbitrarily small measure.

To see this, one can simply take finite sets that are close to the corresponding sets in the Hausdorff distance, and then consider neighborhoods of each set that have arbitrarily small measure. One can also take the neighborhoods sufficiently small so that the sum of any two components of each set do not overlap with the sum of any other two components. In this way, the length of any component in the sumset, and hence the union of all, will also be small. 
\end{remark}

\section{Spectra of Multidimensional Models}
The section is dedicated to the proofs of the main theorems. 
\subsection{The Square Case}
We first provide an informal proof of the square case (i.e., Theorem \ref{t: main theorem}) to give an idea of the construction. The more general version (i.e., Theorem \ref{t: general main theorem}) will be formally proved in the next subsection. 

First, start with two periodic sequences $x_0$ and $y_0$ over $Y$, and then, one can find an interval $I$ for which $\left(\sigma^{x_0}, \sigma^{y_0}\right)$ is overlapping with respect to $I$. By Theorem \ref{t: gap rich theorem}, one can perturb $x_0$ to another periodic sequence, say $x_1$, for which $\sigma^{x_1}$ opens many more gaps. Setting $y_1=y_0$, by \eqref{e: hausdorff distance less than infinity norm}, if $x_1$ is close enough to $x_0$, the spectrum $\sigma^{x_1}$ is close to $\sigma^{x_0}$ and so by Proposition \ref{prop: overlapping multisum}, we still have that $\left(\sigma^{x_1}, \sigma^{y_1}\right)$ is overlapping with respect to $I$. Next, in a similar manner, set $x_2=x_1$ and perturb $y_1$ to a periodic sequence $y_2$ so that $\sigma^{y_2}$ is also much thinner than $\sigma^{y_1}$, but for which $\left(\sigma^{x_2}, \sigma^{y_2}\right)$ is still overlapping with respect to $I$. 

One continues to perturb the spectra in this alternating manner. In the end, one obtains two sequences of periodic sequences over $Y$, $\left(x_k\right), \left(y_k\right)$, such that $\sigma^{x_k}, \sigma^{y_k}$ are each becoming extremely thin as $k\rightarrow \infty$ but so that $\left(\sigma^{x_k}, \sigma^{y_k}\right)$ is overlapping with respect to $I$, for all $k$. 

By delicately perturbing with the proper estimates, one can ensure that the respective limits of $\left(x_k\right), \left(y_k\right)$, given by $x,y\in \mathrm{LP}(\mathbb Z, Y)$, are close to $x_0, y_0$, respectively. Furthermore, by \eqref{e: hausdorff distance less than infinity norm}, we must have that $\sigma^{x_k}, \sigma^{y_k}$ converge to $\sigma^x, \sigma^y$, respectively, in the Hausdorff distance. By controlling the rate of this convergence and the progressive thinning of the spectra $\sigma^{x_k}, \sigma^{y_k}$, this construction can be done in such a way that $\sigma^{x},\sigma^{y}$ both have zero Hausdorff dimension. 

Since, by \eqref{e: hausdorff distance less than infinity norm} and continuity of \eqref{e: cartesian map}, $\sigma^{x_k}+\sigma^{y_k}$ converges to $\sigma^{x}+\sigma^{y}$ in the Hausdorff distance, and also using the fact that $\sigma^x+\sigma^y$ is closed and $I\subset \sigma^{x_k}+\sigma^{y_k}$ for all $k$, it follows that $I\subset \sigma^x+\sigma^y$.

\subsection{The General Case}

The proof of Theorem \ref{t: general main theorem} will be of the same nature. We will start with $d_0$-many periodic spectra and inductively perturb all but one of the spectra, to much thinner ones. We will continue in a similar manner by switching which spectra are perturbed, and which one stays unperturbed. In order to decide these perturbations quantitatively, 
we will start with a technical lemma which follows as a consequence of Theorem \ref{t: gap rich theorem}.
\begin{lemma}\label{l: gap-rich multidimensional lemma}
Suppose that $Y\subset \mathbb R$ is a gap-rich set with exceptional set $S$. 
    Let $x, x^1,\dots, x^d\in \mathrm{Per}\left(\mathbb Z, Y\right)$ and let $I$ be an interval such that $\left(\sigma^{x},\sigma^{x^1},\dots, \sigma^{x^d}\right)$ is overlapping with respect to $I$.
    Then, for each $\epsilon>0$, any integer $P>0$, any compact interval $F$ containing the $\epsilon$-neighborhood of $\sigma^x\cup \bigcup_{l=1}^d\sigma^{x^l}$, and any sufficiently small $\gamma>0$, there exist $y^1,\dots, y^d\in\mathrm{Per}(\mathbb Z, Y)$, and an integer $p>P$ such that 
\begin{itemize}
    \item $\left(\sigma^x, \sigma^{y^1},\dots, \sigma^{y^d}\right)$ is overlapping with respect to $I$
        \item $\left|x^i-y^i\right|_\infty<\epsilon$
        \item For $F^\gamma:=F\setminus B_{\gamma}(S)$, we have $\mathrm{int}\left(F^\gamma\right)\cap \sigma^{y^i}\neq \emptyset$ for all $i=1,\dots, d$
        \item For each $i=1,\dots, d$, the sequence $y^i$ has period $p$ and 
        \begin{equation}
            \left| F^\gamma \cap \sigma^{y^i}\right|\leq \exp\left(-\sqrt{p}\right)
        \end{equation}
\end{itemize}
\end{lemma}

\begin{proof}
Let $\epsilon>0$. Choose $\gamma_0>0$ so that $\mathrm{int}\left(F^{2\gamma_0}\right)$ has non-trivial intersection with each spectrum $\sigma^x, \sigma^{x^1},\dots, \sigma^{x^d}$. 

By Proposition \ref{prop: overlapping multisum}, there is a $\delta>0$ so that if for each $i=1,\dots, d$, the set $B^i$ is a UFI with $d_H\left( B^i,\sigma^{x^i}\right)<\delta$, then $\left(\sigma^x, B^1,\dots, B^d\right)$ is overlapping with respect to $I$. 

Set $\epsilon':= \min \{\epsilon, \delta, \gamma_0\}$ and let $\gamma<\gamma_0$. Fix $i=1,\dots, d$. Denote the minimal period of $x^i$ to be $q^i$. By an application of Theorem \ref{t: gap rich theorem}, one can find a constant $c_0(i)>0$ and $N_0(i)\in\mathbb N$ so that for any $N\geq N_0(i)$, there is a $y^i=y^i(N)\in \mathrm{Per}(\mathbb Z, Y)$ of period $Nq^i$ such that $\left|x^i-y^i\right|_\infty<\epsilon'$ and 
\begin{equation}
    \left|F^\gamma\cap \sigma^{y^i}\right|<\exp\left(-c_0(i)N\right).  
\end{equation}
Now, let $p>P$ be a large enough multiple of $\prod_{i=1}^d q^i$ such that $p>\max\limits_i\left\{q^iN_0(i)\right\}$ and $\sqrt{p}\leq \min\limits_{i}\left\{\frac{c_0(i)}{q^i}\right\}p$. We then set $y^i:=y^i\left(\frac{p}{q^i}\right)$, and it follows that these sequences satisfy the second and fourth items. 

By \eqref{e: hausdorff distance less than infinity norm}, we have $d_H\left(\sigma^{x^i}, \sigma^{y^i}\right)<\epsilon'\leq \gamma_0$, so we necessarily have $\mathrm{int}\left(F^{\gamma}\right)\cap \sigma^{y^i}\neq \emptyset$.

Lastly, since again by \eqref{e: hausdorff distance less than infinity norm}, we have $d_H\left(\sigma^{x^i},\sigma^{y^i}\right)<\epsilon'\leq \delta$ for each $i=1,\dots, d$, it follows that $\left(\sigma^x, \sigma^{y^1},\dots, \sigma^{y^d}\right)$ is overlapping with respect to $I$. 
\end{proof}

We now give the formal proof of Theorem \ref{t: general main theorem}. The construction is similar to that of \cite[Proof of Theorem~2.9]{FGH2026}, specifically when the authors prove that for any gap-rich set $Y$, the spectra $\sigma^x$ have zero Hausdorff dimension for a dense set of elements $x\in \mathrm{LP}\left(\mathbb Z, Y\right).$  
\begin{proof}[Proof of Theorem \ref{t: general main theorem}.]

Let $\epsilon>0$ and let $x_0^1,\dots, x_0^{d_0}\in \mathrm{Per}(\mathbb Z, Y)$ be arbitrary. Suppose that $I$ is an interval so that $\left(\sigma^{x^1_0},\dots, \sigma^{x^{d_0}_0}\right)$ is overlapping with respect to $I$. Note that such an $I$ exists since each spectrum $\sigma^{x^i_0}$, $i=1,\dots, d_0$, is a UFI. Let $F$ be a compact interval that contains the $\epsilon$-neighborhood of $\bigcup_{i=1}^{d_0} \sigma^{x^i_0}$. Fix $\left( \omega_k^1,\dots, \omega_k^{d_0}\right)$ to be a sequence of tuples of $0$'s and $1$'s such that 

    \begin{itemize}
        \item For each $k$, there is exactly one $i=i(k)\in \{1,\dots, d_0\}$ such that $\omega^{i}_k=1$
        \item For each tuple $(i_1,\dots, i_{d_0-1})\in \left\{1,\dots, d_0\right\}^{d_0-1}$, there is a subsequence $k(m)$ such that $\omega_{k(m)}^{i_1}=\cdots=\omega_{k(m)}^{i_{d_0-1}}=0$ for all $m\in\mathbb N$
    \end{itemize} 
    By applying Lemma \ref{l: gap-rich multidimensional lemma} inductively, for each $k\in\mathbb N$, we may find elements $x^1_k,\dots, x^{d_0}_k\in \mathrm{Per}(\mathbb Z, Y)$ along with decreasing sequences of positive numbers $\left(\epsilon_k\right)$, $\left(\gamma_k\right)$ both converging to $0$, and a non-decreasing sequence of positive integers $\left(p_k\right)$, diverging to $\infty$,  such that
    \begin{itemize}
    \item $\left(\sigma^{x^1_k},\dots, \sigma^{x^{d_0}_k}\right)$ is overlapping with respect to $I$
    \item $\left|x^i_{k}-x^i_{k-1}\right|_\infty<\epsilon_k$ for all $i=1,\dots, d_0$
    \item If $\omega_k^i=1$, then $x^i_k=x^i_{k-1}$
    \item For $F_k:= F\setminus B_{\gamma_k}(S)$, we have $\mathrm{int}\left(F_k\right)\cap \sigma^{x^i_k}\neq \emptyset$ for each $i=1,\dots, d_0$
        
        \item For each $i$ satisfying $\omega_k^i=0$, the sequence $x^i_k$ has period $p_k$ and 
        \begin{equation}\label{e: meaure if thin spectra in construction}
            \left| F_k\cap \sigma^{x^i_k}\right|<\exp\left(-\sqrt{p_k}\right),
        \end{equation}
        \item For each $k\in\mathbb N$, we have 
        \begin{equation}\label{e: quantity for epsilon sequence}
    \epsilon_k<\min\left\{ \frac{1}{2}\epsilon_{k-1} , \frac{1}{2}\min_i\left\{\left| F_{k-1}\cap \sigma^{x^i_{k-1}}\right|\right\} \right\}
\end{equation}
with $\epsilon_0:=\epsilon$ and $F_0:=F$. 
    \end{itemize}

   For $i=1,\dots, d_0$, let $x^i\in \mathrm{LP}(\mathbb Z, Y)$ be the limit of $\left(x^i_k\right)$, which by \eqref{e: quantity for epsilon sequence}, is $\epsilon$-close to $x_0^i$. 
   
   By \eqref{e: hausdorff distance less than infinity norm} and continuity of the map \eqref{e: cartesian map}, the sets $\sum_{i=1}^{d_0}\sigma^{x^i_k}$ converge to the set $\sum_{i=1}^{d_0}\sigma^{x^i}$ in the Hausdorff distance as $k\rightarrow \infty$. Since $I\subset \sum_{i=1}^{d_0}\sigma^{x^i_k}$ for all $k$, and since $\sum_{i=1}^{d_0}\sigma^{x^i}$ is closed, it follows that $I\subset \sum_{i=1}^{d_0}\sigma^{x^i}$. 
   
   Let $\left(i_1,\dots, i_{d_0-1}\right)\in\{1,\dots, d_0\}^{d_0-1}$ be an arbitrary tuple. We will show that the set $\sum_{l=1}^{d_0-1}\sigma^{x^{i_l}}$ has zero Hausdorff dimension. By assumption, there exists a subsequence $k(m)$ such that $\omega_{k(m)}^{i_1}=\cdots=\omega_{k(m)}^{i_{d_0-1}}=0$ for all $m\in\mathbb N$. We first show that $\sum_{l=1}^{d_0-1}\left(F_{m}\cap\sigma^{x^{i_l}}\right)$ has zero Hausdorff dimension for all $m\in\mathbb N$. 

Let $m^*\in\mathbb N$ be arbitrary. Notice that $B_{\gamma_{m^*}}(S)\cap F$ is a union of finitely many intervals. Let $C\left(m^*\right)$ be the number of components of this set and denote the endpoints of these components by $a_1,\dots, a_{2C\left(m^*\right)}$. 

Fix $l=1,\dots, d_0-1$. For all $m>m^*$, since $F_{m^*}\subset F_{k(m)}$ and $\sigma^{x^{i_l}_{k(m)}}$ has at most $p_{k(m)}$-many components, by \eqref{e: meaure if thin spectra in construction}, the set $F_{m^*}\cap \sigma^{x^{i_l}_{k(m)}}$ can be covered by $\left(p_{k(m)}+2C\left(m^*\right)\right)$-many intervals of length no greater than $\exp\left(-\sqrt{p_{k(m)}}\right)$. Let $\left\{I_j\right\}_{j=1}^{p_{k(m)}+2C\left(m^*\right)}$ be such a covering. Then, the collection of sets 
\begin{equation}
    \mathcal U:=\left\{ B_{\delta(m,l)}\left(I_j\right) \right\}_{j=1}^{p_{k(m)}+2C\left(m^*\right)}\cup\left\{ B_{\delta(m,l)}\left(a_t\right) \right\}_{t=1}^{2C\left(m^*\right)}
\end{equation}
serves as a covering for $F_{m^*}\cap \sigma^{x^{i_l}}$, where $\delta(m,l):=d_H\left(\sigma^{x^{i_l}_{k(m)}}, \sigma^{x^{i_l}}\right)$.  However, by \eqref{e: hausdorff distance less than infinity norm}, \eqref{e: quantity for epsilon sequence}, and \eqref{e: meaure if thin spectra in construction}, we have 
\begin{align*}
     \delta(m,l)&\leq \left|x_{k(m)}^{i_l}-x^{i_l}\right|_{\infty} \leq \sum_{k=k(m)+1}^\infty  \epsilon_k\\ 
     &\leq 2\epsilon_{k(m)+1}\leq \min_i\left\{\left| F_{k(m)}\cap \sigma^{x^i_{k(m)}}   \right|\right\} \leq \exp\left(-\sqrt{p_{k(m)}}\right).
\end{align*}
In other words, $F_{m^*}\cap \sigma^{x^{i_l}}$ can be covered by $\tilde N(m):=\left(p_{k(m)}+4C\left(m^*\right)\right)$-many intervals of length no greater than $3\exp\left(-\sqrt{p_{k(m)}}\right)$. It follows that the sum of these sets, $\sum_{l=1}^{d_0-1}\left(F_{m^*}\cap\sigma^{x^{i_l}}\right)$, can be covered by $\tilde N(m)^{d_0-1}$-many intervals of length $\leq 3\left(d_0-1\right)\exp\left(-\sqrt{p_{k(m)}}\right)$.
   
If $\mathcal V$ is such a covering, then for any $\alpha>0$, we have 

\begin{equation}
    \sum_{J\in \mathcal V}|J|^{\alpha}\leq \tilde N(m)^{d_0-1}3^{\alpha}\left(d_0-1\right)^{\alpha}\exp\left(-\alpha\sqrt{p_{k(m)}}\right),
\end{equation}
which converges to $0$ as $m\rightarrow\infty$. We conclude that the $\alpha$-Hausdorff measure of $\sum_{l=1}^{d_0-1}\left(F_{m^*}\cap\sigma^{x^{i_l}}\right)$ is zero for all $\alpha>0$, and hence, this set has zero Hausdorff dimension, as needed.

But, since 
\begin{equation}
    \bigcup_{m=1}^{\infty}\sum_{l=1}^{d_0-1}\left(F_{m}\cap \sigma^{x^{i_l}}\right)=\sum_{l=1}^{d_0-1}\left(\sigma^{x^{i_l}}\setminus S\right),
\end{equation}
 and $S$ is discrete,  it follows that $\sum_{l=1}^{d_0-1}\left(\sigma^{x^{i_l}}\setminus  S\right)$ has zero Hausdorff dimension, and hence, the set $\sum_{l=1}^{d_0-1}\sigma^{x^{i_l}}$ also has zero Hausdorff dimension\footnotemark{}. That this set is a Cantor set follows since the sum of compact perfect sets is perfect. 
\end{proof}

\footnotetext{It is a basic induction exercise to show that if $S$ is countable and $A^1\setminus S+\cdots +A^d\setminus S$ has zero Hausdorff dimension, then so does $A^1+\cdots+A^d$.}

\begin{remark}
    If one can choose $F$ so that $F\cap S=\emptyset$, then one can even conclude that $\sum_{l=1}^{d_0-1}\sigma^{x^{i_l}}$ has zero lower box-counting dimension for any tuple $\left(i_1,\dots, i_{d_0-1}\right)\in \left\{1,\dots, d_0\right\}^{d_0-1}$. In this case, one does not need to even involve the exhaustive sets $F_k$. Thus, the fact that a countable union of zero-dimensional sets is also zero-dimensional, is not needed, which is a property that holds for Hausdorff dimension but not necessarily lower box-counting dimension. This same point is noted in \cite[Remark~1.2(g)]{FGH2026}
\end{remark} 

\begin{remark}
   One can also consider a version of Theorem \ref{t: general main theorem} for the \textit{coupled} version of the operator defined by \eqref{e: LP operator definition}. Namely, consider $H_{\lambda, x^1,\dots, x^d}^{(d)}:\ell^2\left(\mathbb Z^d\right)\rightarrow \ell^2\left(\mathbb Z^d\right)$ via
\begin{equation}
     \left[H^{(d)}_{\lambda, x^1,\dots, x^d}u\right]\left(n_1,\dots, n_d\right):=\left[\Delta^{(d)}u\right](n_1,\dots, n_d)+\lambda \sum_{i=1}^d x^i(n_i)u(n_1,\dots, n_d),
\end{equation}
with $\lambda>0$ and $x^i\in \mathrm{LP}(\mathbb Z, \mathbb R)$, $i=1,\dots, d$. 

   In this case, one can show that for any gap-rich set $Y\subset \mathbb R$, any $d_0\geq 2$, and any compact set $Z\subset (0,\infty)$, there is a dense set $\mathcal A=\mathcal A(Z)\subset \mathrm{LP}^{d_0}\left(\mathbb Z, Y\right)$ so that the conclusions of Theorem \ref{t: general main theorem}  hold for the spectra of any operator associated to any element of $\mathcal A$ and $\lambda\in Z$. 
The proof is the same as that of Theorem \ref{t: general main theorem} but instead, one uses a coupled version of Theorem \ref{t: gap rich theorem} \cite[Theorem 4.2]{FGH2026} and the inequality
\begin{equation}
    d_H\left(\sigma\left( H^{(1)}_{\lambda, x} \right), \sigma\left( H^{(1)}_{\lambda, y} \right)\right)\leq \lambda \left|x-y\right|_\infty, \ x,y\in \mathrm{LP}(\mathbb Z, \mathbb R),
\end{equation}
in place of \eqref{e: hausdorff distance less than infinity norm}.

\end{remark}

\bibliographystyle{abbrv}
\bibliography{refs3}

@article{Avila2009,
  author  = {Avila, Artur},
  title   = {On the Spectrum and Lyapunov Exponent of Limit Periodic {S}chr{\"o}dinger Operators},
  journal = {Communications in Mathematical Physics},
  volume  = {288},
  number  = {3},
  pages   = {907--918},
  year    = {2009},
  doi     = {10.1007/s00220-008-0667-2}
}

@article{AvronSimon1981,
  author  = {Avron, Joseph and Simon, Barry},
  title   = {Almost periodic {S}chr{\"o}dinger operators. {I}. Limit periodic potentials},
  journal = {Comm. Math. Phys.},
  volume  = {82},
  number  = {1},
  pages   = {101--120},
  year    = {1981}
}

@article {A1999,
    AUTHOR = {Astels, S.},
     TITLE = {Thickness measures for {C}antor sets},
   JOURNAL = {Electron. Res. Announc. Amer. Math. Soc.},
  FJOURNAL = {Electronic Research Announcements of the American Mathematical
              Society},
    VOLUME = {5},
      YEAR = {1999},
     PAGES = {108--111},
      ISSN = {1079-6762},
   MRCLASS = {28A78 (37C45 37D99)},
  MRNUMBER = {1701889},
       DOI = {10.1090/S1079-6762-99-00068-2},
       URL = {https://doi.org/10.1090/S1079-6762-99-00068-2},
}

@book {DF2024,
    AUTHOR = {Damanik, David and Fillman, Jake},
     TITLE = {One-dimensional ergodic {S}chr\"odinger operators---{II}.
              {S}pecific classes},
    SERIES = {Graduate Studies in Mathematics},
    VOLUME = {249},
 PUBLISHER = {American Mathematical Society, Providence, RI},
      YEAR = {[2024] \copyright 2024},
     PAGES = {vii--xvi and 445--1068},
      ISBN = {978-1-4704-6503-2},
   MRCLASS = {47-01 (35J10 47B36 81Q10 82B44)},
  MRNUMBER = {4840232},
MRREVIEWER = {Christian\ Seifert},
}

@article{DamanikGan2011,
  author  = {Damanik, David and Gan, Zheng},
  title   = {Spectral Properties of Limit-Periodic {S}chr{\"o}dinger Operators},
  journal = {Communications on Pure and Applied Analysis},
  volume  = {10},
  number  = {3},
  pages   = {859--871},
  year    = {2011},
  doi     = {10.3934/cpaa.2011.10.859}
}

@article{DamanikGan2010,
  author  = {Damanik, David and Gan, Zheng},
  title   = {Limit-periodic {S}chr{\"o}dinger operators in the regime of positive {L}yapunov exponents},
  journal = {J. Funct. Anal.},
  volume  = {258},
  number  = {12},
  pages   = {4010--4025},
  year    = {2010}
}

@article{DamanikFillmanGorodetski2019,
  author  = {Damanik, David and Fillman, Jake and Gorodetski, Anton},
  title   = {Multidimensional almost-periodic {S}chr{\"o}dinger operators with {C}antor spectrum},
  journal = {Ann. Henri Poincar{\'e}},
  volume  = {20},
  number  = {4},
  pages   = {1393--1402},
  year    = {2019},
  doi     = {10.1007/s00023-019-00768-5}
}

@article{DamanikFillmanGorodetski2021,
  author  = {Damanik, David and Fillman, Jake and Gorodetski, Anton},
  title   = {Multidimensional {S}chr{\"o}dinger operators whose spectrum features a half-line and a {C}antor set},
  journal = {J. Funct. Anal.},
  volume  = {280},
  number  = {7},
  pages   = {108911},
  year    = {2021},
  doi     = {10.1016/j.jfa.2020.108911}
}

@article{DamanikFillmanLukic2017,
  author  = {Damanik, David and Fillman, Jake and Luki{\'c}, Milivoje},
  title   = {Limit-periodic continuum {S}chr{\"o}dinger operators with zero-measure {C}antor spectrum},
  journal = {J. Spectr. Theory},
  volume  = {7},
  number  = {4},
  pages   = {1101--1118},
  year    = {2017}
}

@article{DamanikGorodetski2018,
  author  = {Damanik, David and Gorodetski, Anton},
  title   = {Spectral transitions for the square {F}ibonacci {H}amiltonian},
  journal = {J. Spectr. Theory},
  volume  = {8},
  number  = {4},
  pages   = {1487--1507},
  year    = {2018}
}

@article{DamanikGorodetskiSolomyak2015,
  author  = {Damanik, David and Gorodetski, Anton and Solomyak, Boris},
  title   = {Absolutely continuous convolutions of singular measures and an application to the square {F}ibonacci {H}amiltonian},
  journal = {Duke Math. J.},
  volume  = {164},
  number  = {8},
  pages   = {1603--1640},
  year    = {2015}
}

@article{EFGL2022,
  author  = {Eichinger, Benjamin and Fillman, Jake and Gwaltney, Ethan and Luki{\'c}, Milivoje},
  title   = {Limit-periodic {D}irac operators with thin spectra},
  journal = {J. Funct. Anal.},
  volume  = {283},
  number  = {12},
  pages   = {109711},
  year    = {2022}
}

@article {FGH2026,
    AUTHOR = {Fillman, Jake and Gradner, Michala N. and Hendricks, Hannah
              J.},
     TITLE = {Thin spectra for periodic and ergodic word models},
   JOURNAL = {J. Funct. Anal.},
  FJOURNAL = {Journal of Functional Analysis},
    VOLUME = {290},
      YEAR = {2026},
    NUMBER = {9},
     PAGES = {Paper No. 111385, 24},
      ISSN = {0022-1236,1096-0783},
   MRCLASS = {47B36 (37A25 47A10)},
  MRNUMBER = {5030423},
       DOI = {10.1016/j.jfa.2026.111385},
       URL = {https://doi.org/10.1016/j.jfa.2026.111385},
}

@article{FillmanLim2026,
  author        = {Fillman, Jake and Lim, Yi-Sheng},
  title         = {On the identification of certain classes of gap-rich sets},
  journal       = {arXiv preprint arXiv:2609.21029},
  year          = {2026},
  eprint        = {2609.21029},
  archivePrefix = {arXiv},
  primaryClass  = {math.SP},
  doi           = {10.48550/arXiv.2609.21029}
}

@article{GorodetskiLunaWood2026,
  author        = {Gorodetski, Anton and Luna, Alexandro and Wood, William},
  title         = {On Sums of ``Small'' {C}antor Sets},
  journal       = {arXiv preprint arXiv:2610.17005},
  year          = {2026},
  eprint        = {2610.17005},
  archivePrefix = {arXiv},
  primaryClass  = {math.DS},
  doi           = {10.48550/arXiv.2610.17005}
}

@article{HareONeil2000,
  author  = {Hare, Kevin G. and O'Neil, Toby},
  title   = {{$N$}-fold sums of {C}antor sets},
  journal = {Mathematika},
  volume  = {47},
  number  = {1--2},
  pages   = {243--250},
  year    = {2000}
}

@article{HuntKanYorke1993,
  author  = {Hunt, Brian R. and Kan, Ittai and Yorke, James A.},
  title   = {When {C}antor sets intersect thickly},
  journal = {Trans. Amer. Math. Soc.},
  volume  = {339},
  number  = {2},
  pages   = {869--888},
  year    = {1993}
}

@article{MoreiraYoccoz2001,
  author  = {Moreira, Carlos Gustavo and Yoccoz, Jean-Christophe},
  title   = {Stable intersections of regular {C}antor sets with large {H}ausdorff dimensions},
  journal = {Ann. of Math.},
  volume  = {154},
  number  = {1},
  pages   = {45--96},
  year    = {2001}
}

@incollection{Newhouse1970,
  author    = {Newhouse, Sheldon E.},
  title     = {Nondensity of axiom {A}(a) on $S^2$},
  booktitle = {Global Analysis},
  series    = {Proc. Sympos. Pure Math.},
  volume    = {14},
  pages     = {191--202},
  publisher = {American Mathematical Society},
  address   = {Providence, RI},
  year      = {1970}
}

@article{Newhouse1979,
  author  = {Newhouse, Sheldon E.},
  title   = {The abundance of wild hyperbolic sets and nonsmooth stable sets for diffeomorphisms},
  journal = {Inst. Hautes {\'E}tudes Sci. Publ. Math.},
  number  = {50},
  pages   = {101--151},
  year    = {1979}
}

@incollection {SS2010,
    AUTHOR = {Schmeling, J\"org and Shmerkin, Pablo},
     TITLE = {On the dimension of iterated sumsets},
 BOOKTITLE = {Recent developments in fractals and related fields},
    SERIES = {Appl. Numer. Harmon. Anal.},
     PAGES = {55--72},
 PUBLISHER = {Birkh\"auser Boston, Boston, MA},
      YEAR = {2010},
      ISBN = {978-0-8176-4887-9},
   MRCLASS = {28A78 (28A80)},
  MRNUMBER = {2742987},
       DOI = {10.1007/978-0-8176-4888-6\_5},
       URL = {https://doi.org/10.1007/978-0-8176-4888-6_5},
}

@book{ReedSimon1980,
  author    = {Reed, Michael and Simon, Barry},
  title     = {Methods of Modern Mathematical Physics. I: Functional Analysis},
  edition   = {2},
  publisher = {Academic Press},
  address   = {New York},
  year      = {1980}
}

@article{Simon2007,
  author  = {Simon, Barry},
  title   = {Equilibrium Measures and Capacities in Spectral Theory},
  journal = {Inverse Problems and Imaging},
  volume  = {1},
  number  = {4},
  pages   = {713--772},
  year    = {2007},
  doi     = {10.3934/ipi.2007.1.713}
}

@article{Solomyak1997,
  author  = {Solomyak, Boris},
  title   = {On the measure of arithmetic sums of {C}antor sets},
  journal = {Indag. Math. (N.S.)},
  volume  = {8},
  number  = {1},
  pages   = {133--141},
  year    = {1997}
}

@article{ShmerkinSolomyak2016,
  author  = {Shmerkin, Pablo and Solomyak, Boris},
  title   = {Absolute continuity of self-similar measures, their projections and convolutions},
  journal = {Trans. Amer. Math. Soc.},
  volume  = {368},
  number  = {7},
  pages   = {5125--5151},
  year    = {2016}
}

@book{Teschl2000,
  author    = {Teschl, Gerald},
  title     = {Jacobi operators and completely integrable nonlinear lattices},
  series    = {Mathematical Surveys and Monographs},
  volume    = {72},
  publisher = {American Mathematical Society},
  address   = {Providence, RI},
  year      = {2000}
}

@article{FalconerYavicoli2022,
  author  = {Falconer, Kenneth and Yavicoli, Alexia},
  title   = {Intersections of thick compact sets in $\mathbb{R}^d$},
  journal = {Math. Z.},
  volume  = {301},
  number  = {3},
  pages   = {2291--2315},
  year    = {2022},
  doi     = {10.1007/s00209-022-02992-y}
}

@article{Yavicoli2023,
  author  = {Yavicoli, Alexia},
  title   = {Thickness and a gap lemma in $\mathbb{R}^d$},
  journal = {Int. Math. Res. Not. IMRN},
  number  = {19},
  pages   = {16453--16477},
  year    = {2023},
  doi     = {10.1093/imrn/rnac319}
}
\setcounter{page}{1}
\end{document}